\documentclass[12pt,reqno]{amsart}
\usepackage{amsmath, amsthm, amsopn, amssymb, microtype,mathtools}
\usepackage{mathrsfs} 
\usepackage[all,cmtip]{xy}
\usepackage{enumerate, tikz, etoolbox, intcalc, geometry, caption, subcaption, afterpage}
\usepackage{tikz-cd}
\usepackage[english]{babel}
\usepackage{comment}
\usepackage[utf8]{inputenc}
\usepackage{graphicx}

\author[U. Bader]{Uri Bader\textsuperscript{1}}
\address{Weizmann Institute of Science, Rehovot, Israel}
\email{uri.bader@gmail.com}

\author[A. Dogon]{Alon Dogon\textsuperscript{2}}
\address{Columbia University, New York, USA}

\email{ad4657@columbia.edu}
\author[M. Glasner]{Michael Glasner\textsuperscript{1}}
\address{Weizmann Institute of Science, Rehovot, Israel}
\email{michael.glasner.a@gmail.com}

\author[Y. Gorfine]{Yuval Gorfine\textsuperscript{1}}
\address{Weizmann Institute of Science, Rehovot, Israel} 
\email{yuval.gorfine@gmail.com}

\thanks{\textsuperscript{1}Weizmann Institute of Science;}
\thanks{\textsuperscript{2}Columbia University.}


\usepackage[colorlinks=true,urlcolor=blue,pdfborder={0 0 0}]{hyperref}
\hypersetup{linkcolor=[rgb]{0,0,0.6}}
\hypersetup{citecolor=[rgb]{0,0.6,0}}
\usepackage[nameinlink]{cleveref}
\crefname{theorem}{Theorem}{Theorems}
\crefname{theorem}{Theorem}{Theorems}
\crefname{mainthm}{Theorem}{Theorems}
\crefname{lemma}{Lemma}{Lemmas}
\crefname{lem}{Lemma}{Lemmas}
\crefname{assumption}{Assumption}{Assumptions}
\crefname{remark}{Remark}{Remarks}
\crefname{prop}{Proposition}{Propositions}
\crefname{defn}{Definition}{Definitions}
\crefname{corollary}{Corollary}{Corollaries}
\crefname{cor}{Corollary}{Corollaries}
\crefname{section}{Section}{Sections}
\crefname{figure}{Figure}{Figures}
\crefname{quest}{Question}{Questions}

\newcommand{\Z}{\mathbb{Z}}

\newcommand{\R}{\mathbb{R}}

\newtheorem{theorem}{Theorem}[section]
\newtheorem{lemma}[theorem]{Lemma}

\newtheorem{corollary}[theorem]{Corollary}

\newtheorem{assumption}[theorem]{Assumption}

\theoremstyle{definition}
\newtheorem{definition}[theorem]{Definition}
\newtheorem{example}[theorem]{Example}
\newtheorem{remark}[theorem]{Remark}

\newtheorem{construction}[theorem]{Construction}

\newcommand{\SL}{\operatorname{SL}}

\newcommand{\Ind}{\operatorname{Ind}}

\makeatletter
\renewcommand\paragraph{\@startsection{paragraph}{4}{\z@}%
  {1.5ex \@plus 1ex \@minus .2ex}{-1em}%
  {\normalfont\normalsize\bfseries}}
\makeatother

\newcommand{\im}{\operatorname{Im}}
\newcommand{\Hil}{L^2_0(X)}

\title{On the strong spectral gap conjecture}

\begin{document}

\begin{abstract}
    We prove a corrected version of Bader and Sauer's strong spectral gap conjecture.
    For a semisimple group of higher rank $G$ and an irreducible lattice $\Gamma\leq G$, every $\Gamma$-representation with almost invariant vectors has a subrepresentation that extends to $G$. Moreover, the different factors of $G$ may fail to have spectral gap on the induced representation, but only on orthogonal subspaces. As a result, we obtain character rigidity, Stuck-Zimmer rigidity for p.m.p actions and cofinitness of coamenable subgroups for all higher rank lattices in semisimple groups in full generality.
    We also establish property $(\tau)$ by proving a uniform spectral gap for all finite quotients, regardless of the congruence subgroup property.
    Finally, we prove several conjectures of Bader and Sauer regarding cohomology with unitary coefficients.
\end{abstract}
\maketitle

\section{Introduction}
Irreducible lattices in semisimple groups of higher rank are the prototype of rigid groups.
Many rigidity properties were proven for such lattices, in full generality. A classic example of such a result is the Margulis normal subgroup theorem.
There was, however, a gap: a plethora of further conjectural properties were proven only for lattices in simple groups of higher rank, and remained open for irreducible lattices in semisimple groups with more than one simple factor.
In this article we mind the gap.


The failure of Kazhdan's Property (T) stands out as the prominent technical obstacle for extending known rigidity theorems from the simple case to the general semisimple case.
We recall that a lattice $\Gamma$ has property (T) if and only if the ambient Lie group $G$ does.
If $G$ does not have property (T) then it has a unitary representation with almost invariant vectors but lacking invariant vectors, and the restriction of this representation to $\Gamma$ shares these properties.
Our main result pins down the reason $\Gamma$ might not have property (T), \emph{the only obstruction for $\Gamma$ to possess property (T) is $G$}. If a $\Gamma$-representation has almost invariant vectors, then it has a subrepresentation restricted from $G$ as above.
\begin{theorem}[Spectral Gap]\label{thm:weakmain}
    Let $G$ be a semisimple group of higher-rank with no compact factors and let $\Gamma$ be an irreducible lattice in $G$. Let $V$ be a unitary $\Gamma$-representation.
    Then there is a decomposition of $\Gamma$-representations $V=U\oplus W$, such that $U$ is a $\Gamma$-representation with no almost invariant vectors and $W$ is the restriction to $\Gamma$ of a $G$-representation.
\end{theorem}

Theorem \ref{thm:weakmain} was conjectured by Bader and Sauer \cite[Conjecture~105]{BaderSauerSurvey} and by Shalom \cite{Shalom_unpublished}.
As we shall see, it removes the obstacle mentioned above for extending many known rigidity results from the simple to the semisimple case.

Theorem \ref{thm:weakmain} states that the representations $U$ has spectral gap. This is equivalent to $H^1(\Gamma,U)$ being Hausdorff.
Bader and Sauer conjectured further that the decomposition $V=U\oplus W$ above
could be taken so that 
$H^i(\Gamma,U)=0$ for every degree $i$ smaller than the rank of $G$ \cite[Conjecture 1.5]{BaderSauer}.
In \cite{BaderSauerSurvey} they explained how \cite[Conjecture 1.5]{BaderSauer} follows from a conjectural generalization of Theorem \ref{thm:weakmain} which they termed the Strong Spectral Gap Conjecture \cite[Conjecture~106]{BaderSauerSurvey}.
It turns out that the latter is false as stated, but true in spirit. We will come back to this in Example \ref{example:counterexample}. The following theorem is the corrected version of \cite[Conjecture 106]{BaderSauerSurvey}, which is still strong enough to imply the vanishing of cohomology below the rank \cite[Conjecture 1.5]{BaderSauer}. It concerns a further decomposition of the representation $U$, which identifies the places in the induced representation where the factors of $G$ may fail to have a spectral gap. For the next theorem, we will use the following terminology:
\begin{definition}
    A unitary representation of $\Gamma$ is said to be \textit{disjoint from $G$-representations} if it does not admit any subrepresentation which extends continuously to a unitary $G$-representation. 
\end{definition}
Theorem \ref{thm:weakmain} states that $\Gamma$-representations which are disjoint from $G$-representations have a spectral gap.
\begin{theorem}[Strong Spectral Gap]\label{thm:main}
In the setting of Theorem \ref{thm:weakmain}, denote the simple factors of $G$ by $G_1$,...,$G_r$.
Let $V$ be a representation of $\Gamma$ which is disjoint from $G$-representations. Then $V$ decomposes as:
$$V=V_0 \oplus V_1 \oplus \cdots \oplus V_r$$
so that each factor $G_i$ has a spectral gap on $\mathrm{Ind}_\Gamma^G(V_j)$ whenever $i \ne j$.
\end{theorem}

\subsection{Convention}\label{subsec:convention}
By a \textit{semisimple group} we mean a group of the form $G=\prod_{i=1}^r \mathbf{G}_i(k_i)$, where each $k_i$ is a local field of characteristic zero and $\mathbf{G}_i$ is a connected and simply connected, simple $k_i$-algebraic group. We write $G_i=\mathbf{G}_i(k_i)$. $G$ is said to be of \textit{higher rank} if $\sum_{i=1}^r \mathrm{rank}_{k_i}(\mathbf{G}_i) \geq 2$.

\subsection{Consequences}
Many rigidity theorems for higher rank lattices require a spectral gap argument in their proof.
The preeminent example is Margulis' normal subgroup theorem \cite{margulis1979finiteness, margulis1978quotient}. In order to prove that a normal subgroup $N$ of a higher rank lattice $\Gamma$ has finite index, Margulis showed that the quotient $\Gamma / N$ is both amenable and has property (T). The amenability part works equally well for lattices with and without property (T). The property (T) part is immediate when $\Gamma$ has (T), but otherwise another argument is necessary, which exploits the nature of lattices of product type \cite[Section IV.3]{Margulis}. 
Theorem \ref{thm:main} gives a unified approach to resolve this, along with many of the conjectures where a spectral gap argument is missing for lattices without property (T).

We note by passing that lattices of product type have rigidity phenomena even beyond the semisimple world \cite{shalom2000rigidity, Bader-Shalom}. In this spirit, our Theorem \ref{thm:main} also follows from the more general Theorem \ref{thm:main_lcsc}, for locally compact groups.

For the rest of this introduction, we fix a semisimple group of higher rank $G$ and an irreducible lattice $\Gamma \leq G$,
and elaborate on several consequences of Theorems \ref{thm:weakmain} and \ref{thm:main}.
The proofs of the results mentioned below will be give in \S\ref{subsec:ss}.

\paragraph{IRS rigidity}
A generalization of the normal subgroup theorem to the realm of ergodic theory is the Stuck-Zimmer theorem. 

\begin{theorem}\label{thm:sz}
    Assume $G$ is center free. Every ergodic p.m.p action of $\Gamma$ is essentially free or essentially transitive. Equivalently, every non-trivial ergodic IRS of $\Gamma$ is supported on finite index subgroups of $\Gamma$.
\end{theorem}
Theorem \ref{thm:sz} was proved by Stuck-Zimmer and Nevo-Zimmer in \cite{SZ, NevoStuckZimmer} and extended to the non-Archimedean case by Levit in \cite{Levit}, both under the assumption of property (T). For many years, it has been conjectured that the (T) assumption is redundant. Most  cases were recently resolved: first for non-uniform lattices in \cite{DGGHL} and then for all lattices in real Lie groups in \cite{Machado-Yifrach}. Theorem \ref{thm:weakmain} proves the remaining $p$-adic and mixed cases.

\paragraph{Character rigidity}
A generalization of Theorem \ref{thm:sz}, from the perspective of character theory and operator algebras, is \emph{character rigidity}. Recall that a \textit{trace} on $\Gamma$ is a positive definite, normalized, conjugation-invariant function, and a \emph{character} is an extremal trace. These generalize character theory of finite groups.
For the notion of \textit{charfiniteness} see \cite{BBHP}.

\begin{theorem}\label{thm:char rig}
    Every character of $\Gamma$ is either finite dimensional, or is supported on the center of $\Gamma$. Moreover, $\Gamma$ is charfinite.
\end{theorem}

It was first observed by Vershik \cite{vershik2011nonfree} that p.m.p. actions give rise to characters.
Through this connection, it was shown by Peterson-Thom \cite{PetersonThom} that Theorem \ref{thm:char rig} implies Theorem \ref{thm:sz}.

Inspired by Margulis' theorems, Connes conjectured Theorem \ref{thm:char rig} for irreducible lattices \cite{Jo00} (see also \cite[Problem 4.2]{Houdayer2022ICM}), and it was first proved by Bekka for $\mathrm{SL}_n(\Z), n \geq 3$ \cite{BekkaCharRig}.
Peterson proved character rigidity \cite{PetersonCharRig} for simple $G$ with property (T). Bader-Boutonnet-Houdayer-Peterson \cite{BBHP} resolved the case of product lattices with at least one factor with property (T) and introduced the related notions of \textit{charmenability} and \textit{charfiniteness}. In \cite{DGGHL}, Theorem \ref{thm:char rig} was proved for non-uniform lattices in full generality, building on ideas from \cite{PetersonThom}.
To the best of our knowledge, character rigidity was not known for any cocompact lattice $\Gamma \leq G$ where $G$ has no factors with property (T).

\paragraph{Coamenable subgroups and actions on CAT(0)-cube complexes} Another consequence of Theorem \ref{thm:main} concerns \emph{coamenable} subgroups. Recall that a subgroup $A \leq \Gamma$ is called \textit{coamenable} if $\Gamma \curvearrowright \Gamma / A$ admits a $\Gamma$-invariant mean, equivalently $\ell^2(\Gamma / A)$ does not have a spectral gap.
If $\Gamma$ has property (T), it follows that every coamenable subgroup of $\Gamma$ is of finite index. It is natural to expect the same from higher rank lattices in full generality. Hartman-Tamuz proved that every IRS of $\Gamma$ is almost surly coamenable \cite{HartmanTamuz}, thus we can think of the following as a deterministic strengthening of Theorem \ref{thm:sz}. 
\begin{theorem}\label{thm:coamenable}
     Every coamenable subgroup of $\Gamma$ is of finite index.
\end{theorem}

As far as we know, even the cases of $\Gamma= \mathrm{SL}_2(\mathbb Z[\sqrt{2}])$ or $\SL_2(\mathbb{Z}[1/p])$ were open, the former being a problem of Glasner and Monod \cite{GlasnerMonod2007}.
Beyond its relation to the Stuck-Zimmer theorem, coamenable subgroups have a relation to actions on nonpositivly curved spaces, as observed by Cornulier \cite[Theorem 1.1]{Cornulier2015}. Cornulier defined property (FW) \cite{cornulier2016group}: Every cellular action of $\Gamma$ on a (possibly infinite dimensional) CAT(0)-cube complex has a fixed point.
Theorem \ref{thm:coamenable} proves his \cite[Conjectures~1.8, 1.9]{Cornulier2015}:

\begin{corollary}
    Irreducible lattices in higher-rank \emph{connected} semisimple Lie groups have Cornulier's property (FW).
\end{corollary}

Note that this is not true for lattices in a semisimple group with a rank-$1$ non archemidian factor, since the lattice acts on the associated Bruhat-Tits tree.

\paragraph{Property ($\tau$) and (T;FD)}
Lattices in higher-rank semisimple groups always have a uniform spectral gap for congruence quotients, a phenomenon often called \textit{the Selberg property} \cite{LubotzkyZuk2003}, after Selberg who proved it for $\mathrm{SL}_2(\Z) \leq \mathrm{SL}_2(\R)$ \cite{selberg1965estimation}\footnote{There are works which refer to the Selberg property as property $(\tau)$. We choose to reserve the latter for uniform spectral gap with respect to all possible finite quotients, not just congruence ones.}. Following works by several authors, Clozel \cite{Clozel} completed the proof of the Selberg property for all lattices. Note that this is not a phenomenon of higher rank, rather an arithmetic phenomenon.
If a group has the congruence subgroup property, the Selberg property becomes Lubotzky and Zimmer's property ($\tau$) \cite{LubotzkyZimmer1989}: spectral gap for representations of all finite quotients. However, for irreducible lattice in higher rank, the congruence subgroup property is not always known. Theorem \ref{thm:main} allows us to deduce property ($\tau$) and (T;FD)  for every higher rank lattice \emph{regardless of the 
congruence subgroup property}, resolving a conjecture of Alex Lubotzky \cite{Lubotzky_unpublished}.

\begin{theorem}\label{thm:tau}
     $\Gamma$ has property (T;FD), the finite dimensional unitary $\Gamma$-representations admit a uniform spectral gap.
     In particular, $\Gamma$ has property ($\tau$).
\end{theorem}

We believe Theorem \ref{thm:tau} can be useful for establishing new cases of the congruence subgroup property, a view that we learned from Alex Lubotzky \cite[Problem 10.4.1]{lubotzky1994discrete}.

\paragraph{Cohomological rigidity}

Beyond generalizations of the normal subgroup theorem, Theorem \ref{thm:main} also has cohomological applications. The following is \cite[Conjecture 1.5]{BaderSauer}: all the unitary cohomology of $\Gamma$ bellow the rank comes from $G$.

\begin{theorem}\label{thm:cohomological rigidity}
    Let $G$ be a semisimple Lie group of rank $r$ and $\Gamma$ an irreducible lattice. Let $V$ be a unitary representation of $\Gamma$. There exists a subspace $V_0 \subseteq V$ on which  which the $\Gamma$-action extends to a $G$-action and such that for every $j < r$,
    $$H^j(\Gamma;V) \cong H^j(\Gamma;V_0) \cong H^j(G;V_0)$$
    where the left map comes from the inclusion $V_0 \to V$ and the right map from the
    restriction from $G$ to $\Gamma$. In particular, if $V$ is disjoint from $G$ then its cohomology vanishes below the rank.
\end{theorem}

A similar theorem holds when $G$ is a semisimple $p$-adic Lie group,
in which case $\Gamma$ is necessarily cocompact.
In the general case, when $\Gamma$ is a non-uniform $S$-arithmetic lattice, a similar theorem holds, but is dependent on \cite[Conjecture~86]{BaderSauerSurvey}; that is, extending Leuzinger-Young's theorem to $S$-arithmetic lattices. A conversation with ChatGPT can convince the reader that this conjecture indeed holds. However, we chose not to include a treatment of this problem in this paper

Finally, an unconditional form of Theorem \ref{thm:cohomological rigidity} is available in the adelic setting. The following extends \cite[Theorem~G]{BaderSauer} by resolving \cite[Conjecture~1.7]{BaderSauer}. Its proof is obtained by repeating the proof of \cite[Theorem~G]{BaderSauer}, using Theorem \ref{thm:main} whenever needed, as in the proof of Theorem \ref{thm:cohomological rigidity}.
\begin{theorem}\label{thm:adelic cohom rigidity}
    Let $F$ be a number field and let $\mathbf{G}$ be a connected and simply connected almost simple $F$-algebraic group. Let $\mathbb{A}(F)$ be the ring of adeles of $F$. Let $V$ be a unitary $\mathbf{G}(F)$-representation. Then there exists a $\mathbf{G}(F)$-subrepresentation $V_0$ on which the representation extends to $\mathbf{G}(\mathbb{A}(F))$ such that $H^*(\mathbf{G}(F);V^\perp)=0$. In particular, the maps
    $$H^\ast(\mathbf{G}(\mathbb{A}(F));V_0)\to H^\ast(\mathbf{G}(F); V_0) \to H^\ast(\mathbf{G}(F); V)$$
are isomorphisms, where the first map comes from the restriction from $\mathbf{G}(\mathbb A(F))$ to
$\mathbf{G}(F))$ and the second map comes from the inclusion of $V_0$ in $V$.
\end{theorem}
\subsection{Idea of the proof and structure of the paper}
Our main Theorems \ref{thm:weakmain} and \ref{thm:main} are in the setting of semisimple groups. They follow from the more abstract Theorem \ref{thm:main_lcsc} for locally compact groups. A rough strategy of the proof is the following.

Take a $\Gamma$-representation $V$ which is disjoint from $G$-representations, and induce it to a $G$-representation $U$. We aim to show that different factors of $G$ might have almost invariant vectors, \textit{but not simultaneousl}y: we want to separate the subspaces on which two such factors $G_1,G_2$ act with potential almost invariants. Some useful generalities on induction are established in \S\ref{sec:generalities}. The induced representation $U$ is realized on the space of $\Gamma$-equivariant square-integrable sections from $G$ to $V$.  A spectral gap for $G_1$ and $G_2$ on subspaces of $U$ can be detected by estimating the operator norm of admissible measures $\mu_i\in \mathrm{Prob}(G_i)$. The crucial idea is to consider the algebra of functions $L^\infty(G/\Gamma)$. Elements in $L^\infty(G / \Gamma)$ have two roles. First, they act as operators on $U$ by pointwise multiplication, playing a central role in Mackey's theory of induced representations. Secondly, they are elements in $L^2(G/\Gamma)$, a space on which $G_1$ and $G_2$ are \textit{assumed} to have a spectral gap (or rather in $L^2_0(G/\Gamma)$). The technical heart of the paper lies in \S\ref{sec:OP}, where we use both these perspectives to transfer the spectral gap assumption on $L^2_0(G/\Gamma)$ to an estimate on the norm of the operator $\mu_1f\mu_2$ on $U$, where $f \in L^\infty(G / \Gamma) \cap L^2_0(G / \Gamma)$. If this operator has small norm then multiplication by $f$ can not move almost $G_2$-invariant vectors to almost $G_1$-invariant vectors. In \S\ref{sec:SSG} we use the assumption that $V$ is disjoint from $G$-representations to obtain the final conclusion. \S\ref{subsec:ss} then applies Theorem \ref{thm:main_lcsc} to semisimple groups, and proves the different consequences mentioned in the introduction.

\subsection{Arbitrary characteristic}
Our main Theorems \ref{thm:main} and \ref{thm:weakmain} remain true also for the case of arbitrary characteristic. The assumption of characteristic zero is used to derive Theorem \ref{thm:main} from Theorem \ref{thm:main_lcsc}. Indeed, Theorem \ref{thm:main} follows from \ref{thm:main_lcsc} once Assumption \ref{SGass} is satisfied, which is the spectral gap of the factors on $L^2_0(G/\Gamma) \otimes \overline{L^2_0(G/\Gamma)}$. For characteristic zero, this assumption follows from Clozel's \cite{Clozel} and Gorfine's \cite{Gorfine} works.
Both of these inputs hold in arbitrary characteristic. This was verified with AI, but was not human-verified as well.

\subsection{Acknowledgments}

The authors deeply thank Alex Lubotzky for many insightful conversations from the beginning of this project and his continual support. 
A. D. thanks the support from Simons Foundation through a Simons junior fellowship. Y.G. was supported by a Clore Scholars grant.

\subsection{AI statement}

 Theorem \ref{thm:main_lcsc} initially discovered during interactions with ChatGPT pro in a temporary chat on 13.12.2026, while exploring spectral gap properties for $\SL_2(\Z[1/2])$. With further help from ChatGPT, the authors then digested, conceptualized, and completely rewrote the proof included here. The work was supported in part by a grant of access to OpenAI models through ChatGPT for Academic Researchers program. 
The variety of applications of the main theorem were previously known to the authors, and were extensively discussed in \cite{BaderSauerSurvey} as well.
The authors take full responsibility for the content of this paper.

\section{Generalities on Induction}\label{sec:generalities}
In this section we state some general, yet very useful observations regarding induction of unitary representations.
We refer to \cite[Chapter 6]{Folland} for background on induced representations.
Let $G$ be a locally compact second countable group, let $\Gamma<G$ be a lattice, and let $V$ be a unitary representation of $\Gamma$. Put $X=G/\Gamma$, with its invariant probability measure $m$, and write $U=\Ind_\Gamma^G V$. We realize $U$ as the relatively square-integrable maps $u\colon G\to V$ satisfying $u(g\gamma)=\gamma^{-1}u(g)$, with $G$ acting by left translation. For $u\in U$, write $|u|$ for the function $g\Gamma\mapsto\|u(g)\|_V$
which is well defined on $X$. Relative square integrability here means that $|u|$ is in $L^2(X)$.
We identify $L^\infty (X) \leq L^\infty(G)$ as the subalgebra of right $\Gamma$-invariant functions, and for $f\in L^\infty(X)$ we use $f$ also for the corresponding multiplication operator on $U$.

Throughout the proof, we will use several correspondences between the spaces $V$ and $U$. The basic correspondence, between $\Gamma$-subrepresentations and $G$-subrepresentations, is the following.
\begin{lemma}\label{lem:basic}
Induction gives an inclusion-preserving bijection $V_0\mapsto \Ind_\Gamma^G V_0$ between closed $\Gamma$-subrepresentations of $V$ and closed $G$-subrepresentations of $U$ invariant under multiplication by $L^\infty(X)$.
\end{lemma}
\begin{proof}
The orthogonal projection onto a closed $G$- and $L^\infty(X)$-invariant subspace commutes with both actions. By \cite[Theorem~6.31]{Folland}, it is induced from a unique orthogonal projection on $V$ commuting with $\Gamma$. Conversely, the sections taking values in a closed $\Gamma$-subrepresentation $V_0$ are invariant under both actions.
\end{proof}
\begin{definition}\label{def:envelope}
    Given a subspace $U_0\subseteq U$, its envelope in $V$ is the smallest closed $\Gamma$-subrepresentation of $V$ whose induction contains $U_0$.
Equivalently, the envelope is the subrepresentation of $V$ corresponding under Lemma \ref{lem:basic} to the closed $G$  and $L^\infty(X)$-invariant span
\[
\overline{\operatorname{span}}\{fgu:f\in L^\infty(X),\ g\in G,\ u\in U_0\}.
\]
\end{definition}
We now move to discuss spectral gaps on $U$ and $V$. Throughout, we will work with \textit{admissible} probability measures $\mu$ on $G$. For us, this will mean $\mu$ is assumed  symmetric, absolutely continuous with respect to Haar measure, and have its support contain an identity neighborhood which generates $G$ as a semigroup. Such measures always exist for locally compact compact second countable groups. Let $G$ act unitarily on a Hilbert space $W$. The measure $\mu$ acts on $W$ by convolution. The operator $\mu \in B(W)$ is a self adjoint contraction, and $W$ has spectral gap if and only if $\| \mu \|_{op} < 1$ \cite[Proposition~G.4.2]{bdlv}. By replacing $\mu$ with $\mu\ast\mu$ we may (and will) assume $\mu$ is a positive operator. 
    
A measure-preserving action on a probability space $(Y,\nu)$ has spectral gap if the associated unitary representation on $L^2_0(Y)$ has spectral gap. Following Margulis, we say that a lattice $\Gamma$ is \textit{weakly cocompact} if $G$ has spectral gap on $L^2_0(G/\Gamma)$. The following is \cite[Theorem~III.1.11]{Margulis}:

\begin{lemma}\label{lem:transfer}
If $U=\Ind_\Gamma^G V$ has spectral gap, then $V$ has spectral gap. If $\Gamma$ is weakly cocompact, then the converse holds.
\end{lemma}

\begin{construction}\label{cons:gap}
Let $H<G$ be a closed subgroup and fix an admissible probability measure $\mu$ on $H$ whose averaging operator is positive. For $0<\alpha<1$, let
\[
E_{\mu,\alpha}=\mathbf 1_{[\alpha,1]}(\mu)
\]
be the spectral projection associated with the interval $[\alpha, 1]$ for $\mu$ acting on $U$. Let $V_\alpha$ be the envelope of $\im E_{\mu,\alpha}$ in $V$, as defined in Definition \ref{def:envelope}. This givls an orthogonal decomposition $V=V_\alpha\oplus V_\alpha^\perp$. Since $\Ind_\Gamma^G(V_\alpha^\perp)$ is orthogonal to $\im E_{\mu,\alpha}$, the operator norm of $\mu$ on it is at most $\alpha$. Thus $\Ind_\Gamma^G(V_\alpha^\perp)$ has spectral gap for $H$, and therefore for $G$. In particular, by Lemma~\ref{lem:transfer}, $V_\alpha^\perp$ has spectral gap.
\end{construction}

Our last goal for this section is to enrich the correspondence in Lemma \ref{lem:basic} with the information of which $\Gamma$-subrepresentations of $V$ extend to $G$. A subspace $W\subseteq U$ is said to be of \textit{constant-norm} if for every $w \in W$, $|w|$ is almost everywhere constant. Suppose the action on $V$ extends continuously and unitarily to $G$. Then
\[
U\simeq V\otimes L^2(X),\qquad
u\longmapsto [g\Gamma\longmapsto g\,u(g)],
\]
with the diagonal $G$-action on the tensor product. The trivial summand $\mathbb C1\subseteq L^2(X)$ gives, relative to the chosen extension of the action to $G$, a canonical $G$-embedding of $V$ in $U$
\[ 
v\longmapsto[g\longmapsto g^{-1}v].
\]
Its image is constant-norm.

\begin{lemma}\label{lem:eval}
The closed $G$-invariant constant-norm subspaces of $U$ correspond bijectively to closed $\Gamma$-invariant subspaces of $V$ equipped with a continuous unitary extension of their action to $G$. Inclusion corresponds to inclusion with compatible extensions.
\end{lemma}
\begin{proof}
A closed $\Gamma$-invariant subspace equipped with a $G$-extension embeds into $U$ by the preceding construction. Conversely, let $W\subseteq U$ be closed, $G$-invariant, and constant-norm. Convolution with a continuous compactly supported approximate identity gives a dense subspace of vectors in $W$ which are continuous as maps $G\to V$. For each such $w\in W$, $\|w(g)\|_V=\|w\|_U$ for every $g\in G$. Evaluation at the identity therefore extends to an isometry $T\colon W\to V$. It is $\Gamma$-equivariant because $(\gamma w)(e)=w(\gamma^{-1})=\gamma w(e)$. Transport the $G$-action on $W$ to $T(W)$. The two constructions are inverse and preserve inclusions.
\end{proof}
For a $G$-invariant constant norm subspace $W$ of $U$, the space corresponding to it by Lemma \ref{lem:eval} is precisely the envelope from Definition \ref{def:envelope}. The induction of the envelope is the smallest closed subspace of $U$ containing $W$ and invariant under $G$ and $L^\infty(X)$. $W$ itself corresponds to the trivial summand in this induction. We remark that Zorn's lemma implies that every constant-norm subspace is contained in a maximal one. Let $W$ be a a maximal constant-norm subrepresentation of $U$, and denote its envelope by $V_0 \subseteq V$. Then $V_0^\perp$ is disjoint from $G$-reprsentations. 

The final observation that we need is the following, which follows easily from the fact that $L^\infty(X)$ separates points. We leave its proof for the reader.
\begin{lemma}\label{lem:criterion}
A subspace $W\subseteq U$ is constant-norm if and only if
\begin{equation*}
\langle fu,w\rangle_U
=\left(\int_X f\,dm\right)\langle u,w\rangle_U
\qquad(f\in L^\infty(X),\ u,w\in W).
\end{equation*}
Equivalently:
\begin{equation*}
\langle fu,w\rangle_U
=0
\qquad(f\in L^\infty(X) \cap L^2_0(X),\ u,w\in W).
\end{equation*}

\end{lemma}

\section{Operators on Hilbert spaces over products of groups}\label{sec:OP}
This section is the technical heart of the manuscript.
Its eventual aim is to prove Lemma~\ref{lem:vanishing},
which is the statement that the composition of certain operators is 0.
This will follow by showing that the operator norm of this composition is arbitrarily small, using an estimate given in Lemma~\ref{lem:mixed}.
The bulk of the section is devoted to the proof of the latter.
We will start by a general discussion of how to treat certain composition of operators on Hilbert spaces over products of groups in \S\ref{subsec:gensetup},
and then restricts to a special class of Hilbert spaces of interest in \S\ref{subse:overX}.
By the end of \S\ref{subse:overX} we will prove Lemma~\ref{lem:mixed} and then we will deduce Lemma~\ref{lem:vanishing} in \S\ref{subsec:qulitative}.

\subsection{A general setup} \label{subsec:gensetup}

The aim of this subsection is to prove Lemma~\ref{lem:operator-estimate},
which is a main ingredient in the proof of Lemma~\ref{lem:mixed} that will proved in the next subsection.
While Lemma~\ref{lem:operator-estimate} consists of a technical looking estimate, its proof is actually quite natural once the right setup is explained. We will start with introducing this setup.

Let $(Y,\mu)$ be a probability space and $W$ a Hilbert space.
We consider also the squared probability space $(Y\times Y,\mu\times\mu)$
and the corresponding sequence of isometric embeddings
\begin{equation} \label{diagW}
\begin{tikzcd}[column sep=large]
W \arrow[r,"i"] &
L^2(Y,W) \arrow[r,shift left=0.4ex,"k"] \arrow[r,shift right=0.4ex,"k'"'] &
L^2(Y\times Y,W)
\end{tikzcd}
\end{equation}
given by the \textit{constant section embeddings}
\[
(iv)(y)=v,\qquad
(kw)(y,y')=w(y),\qquad
(k'w)(y,y')=w(y').
\]
The adjoint of $i$ is given by $i^*\phi=\int_Y \phi\,d\mu$. Thus $i^*i$ is the identity on $W$ and $ii^*$ is the orthogonal projection onto its image, the constant sections. We also have $ki=k'i$ and $(k')^*k=k^*k'=ii^*$,
and it easily follows that for every $\phi\in L^2(Y,W)$,
\begin{equation}\label{eq:pairing}
\langle k\phi,k'\phi\rangle_{L^2(Y\times Y,W)}
=\|i^*\phi\|_W^2.
\end{equation}

We will consider the special case where $Y=G$ is a locally compact second countable group and $W$ is a unitary representation of $G$.
Along with the constant section embedding $i:W\to L^2(G,W)$ introduced above, we then also have the \textit{orbit section embedding}
\[
    j:W\to L^2(G,W), \quad jw(g)=g^{-1}w,
\]
and obtain the diagram
\begin{equation} \label{diagWG}
\begin{tikzcd}[column sep=large]
W \arrow[r,shift left=0.4ex,"i"] \arrow[r,shift right=0.4ex,"j"'] &
L^2(G,W) \arrow[r,shift left=0.4ex,"k"] \arrow[r,shift right=0.4ex,"k'"'] &
L^2(G\times G,W).
\end{tikzcd}    
\end{equation}
Note that the $L^2$ spaces above are taken with respect to the probability measures $\mu$ and $\mu\times \mu$ (and not with respect to the Haar measures).
We observe that, as operators on $W$, $j^*i=\mu$ and $i^*j=\check{\mu}$,
where $\mu(w)=\int_G gw\,d\mu(g)$ and $\check{\mu}$ is the image of $\mu$ under the inversion map on $G$. 
Assuming $\mu$ is symmetric, for $w\in W$, we get
\begin{equation} \label{eq:pairingj}
\langle kjw,k'jw\rangle_{L^2(G\times G,W)}
=\|i^*jw\|_W^2=\|\mu(w)\|_W^2.    
\end{equation}

We now treat the case where $G$ is a product.
Let $G=G_1\times G_2$ act on a Hilbert space $U$ by a unitary representation. Let $\mu_1$ and $\mu_2$ be probability measures on $G_1$ and $G_2$, respectively. Equip $G$ with $\mu_1\times\mu_2$. We also write $\mu_1$ and $\mu_2$ for the averaging operators on $U$ given by
\[
\mu_1u=\int_{G_1}s u\,d\mu_1(s),\qquad
\mu_2u=\int_{G_2}t u\,d\mu_2(t).
\]
Fix $T\in B(U)$, 
define $\widetilde T$ on $L^2(G,U)$ by
$(\widetilde T w)(g)=T^{g^{-1}}w(g)$,
and consider the following diagram
\begin{equation} \label{diagU}
\begin{tikzcd}[row sep=1.2em,column sep=2.6em]
& L^2(G_2,U) \arrow[dr,"i_1"] & \\
U \arrow[loop left,"T"] \arrow[ur,"j_2"] \arrow[dr,"j_1"'] &
& L^2(G,U) \arrow[loop right,leftarrow,out=6,in=-6,distance=1.4em,"\widetilde T"] \\
& L^2(G_1,U) \arrow[ur,"i_2"'] &
\end{tikzcd}
\end{equation}
where the $L^2$-spaces are taken with respect to the measure $\mu_1$, $\mu_2$ and $\mu_1\times \mu_2$, the maps $i_1$ and $i_2$ are the \textit{constant section embeddings}
and $j_1$ and $j_2$ be the \textit{orbit section embeddings}.
That is, for $u\in U$, $w_1\in L^2(G_1,U)$, $w_2\in L^2(G_2,U)$, $g_1\in G_1$ and $g_2\in G_2$, the maps are given by
\[ (i_1w_2)(g_1g_2)=w_2(g_2), \quad (i_2w_1)(g_1g_2)=w_1(g_1) \] 
and 
\[ (j_1u)(g_1)=g_1^{-1}u, \quad (j_2u)(g_2)=g_2^{-1}u. \]

In order to reduce the exaggerated number of indices below, we will use $s$ and $t$ for $g_1$ and $g_2$ correspondingly.
Since the two factors commute, $t\bigl[(\widetilde T i_2j_1u)(st)\bigr]=s^{-1}Tt u$. The map $i_1^*$ integrates in $s$, and $j_2^*w=\int_{G_2}t\,w(t)\,d\mu_2(t)$. Hence, after integrating over both $s$ and $t$
\[
j_2^*i_1^*\,\widetilde T\,i_2j_1u
=\iint_{G_1\times G_2}s^{-1}Tt u\,d\mu_1(s)\,d\mu_2(t)
=\check{\mu}_1T\mu_2u,
\]
where, as usual, $\check{\mu}_1$ is the image of $\mu_1$ under the inversion map on $G_1$.
Below we will conveniently assume that the measures $\mu_1$ and $\mu_2$ are symmetric, thus the last equation reads
\begin{equation}\label{eq:averaging}
j_2^*i_1^*\,\widetilde T\,i_2j_1u
=\mu_1T\mu_2u.
\end{equation}

This equation is useful in estimating the operator norm of $\mu_1T\mu_2$, 
which will be done in the following lemma.

\begin{lemma}\label{lem:operator-estimate}
Let $G=G_1\times G_2$ act on a Hilbert space $U$ by a unitary representation and let $\mu_1$ and $\mu_2$ be symmetric probability measures on $G_1$ and $G_2$.
Then for every $T\in B(U)$ and $u\in U$,
\[
\|\mu_1T\mu_2u\|_U^2
\leq
\iint_{G_1\times G_1}
\left\langle
\mu_2\!\left((T^{s'^{-1}})^*T^{s^{-1}}\right)s^{-1}u,\,
s'^{-1}u
\right\rangle_U
\,d\mu_1(s)\,d\mu_1(s').
\]
\end{lemma}

The expression $\mu_2\!\left((T^{s'^{-1}})^*T^{s^{-1}}\right)$ should be understood by applying to $A=(T^{s'^{-1}})^*T^{s^{-1}}$ the convention
that for $A\in B(U)$, $\mu_2(A)$ denotes the weak operator integral against $\mu_2$ of the $t$-conjugations $A^t\in B(U)$, $t\in G_2$.

The idea behind the proof is to consider simultaneously both diagrams \eqref{diagW} and \eqref{diagU} where in the former set $Y=G_1$, $W=L^2(G_2,U)$ and $i=i_1$,
and in the latter we use the identification $L^2(G,U) \cong L^2(G_1,W)$.
\[
\begin{tikzcd}[row sep=1.2em,column sep=2.1em]
& W \arrow[dr,"i_1"] & & \\
U \arrow[loop left,"T"] \arrow[ur,"j_2"] \arrow[dr,"j_1"'] &
& L^2(G_1,W)~ \arrow[loop above,leftarrow,"\widetilde T"]
  \arrow[rd,shift left=1.2ex,"k"] \arrow[rd,shift left=0.4ex,"k'"'] &
 \\
& L^2(G_1,U) \arrow[ur,"i_2"'] & & L^2(G_1\times G_1,W)
\end{tikzcd}
\]
Using \eqref{eq:averaging}, we will associate with each element $u \in U$ an element $w \in W$ whose norm dominates the norm of $\mu_1T\mu_2u$ and using \eqref{eq:pairing} we will express the norm of this $w$ as an inner product in $L^2(G_1\times G_1,W)$.
We are just left to write it up formally.

\begin{proof}
Set $\phi=\widetilde T i_2j_1u\in L^2(G,U)$
and $w=i_1^*\phi$.
By \eqref{eq:averaging} 
we have $j_2^*w=\mu_1T\mu_2u$, thus by the contractivity of $j_2^*$ we get
$\|w\|\geq \|\mu_1T\mu_2u\|$.
By \eqref{eq:pairing}, upon identifying $L^2(G_1\times G_1,W)$ with $L^2(G_1\times G_1\times G_2,U)$,
we get 
\[ \|\mu_1T\mu_2u\|_U^2 \leq \|w\|_W^2
=\|i_1^*\phi\|^2_W=
\langle k\phi,k'\phi\rangle_{L^2(G_1\times G_1\times G_2,U)}. \]
For a fixed $(s,s',t)\in G_1\times G_1\times G_2$,
we have
$k\phi(s,s',t)=T^{s^{-1}t^{-1}}s^{-1}u$
and $k'\phi=T^{s'^{-1}t^{-1}}s'^{-1}u$,
thus 
\[ \langle k\phi(s,s',t),k'\phi(s,s',t)\rangle_U
=
\left\langle T^{s^{-1}t^{-1}}s^{-1}u,\,
T^{s'^{-1}t^{-1}}s'^{-1}u\right\rangle_U
\]
\[
=
\left\langle
\left((T^{s'^{-1}})^*T^{s^{-1}}\right)^{t^{-1}}s^{-1}u,\,
s'^{-1}u
\right\rangle_U,
\]
and therefore,
\[ 
\int_{G_2} \langle k\phi(s,s',t),k'\phi(s,s',t)\rangle_U\, d\mu_2(t)
= \int_{G_2} \left\langle
\left((T^{s'^{-1}})^*T^{s^{-1}}\right)^{t^{-1}}s^{-1}u,\,
s'^{-1}u
\right\rangle_U\, d\mu_2(t)
\]
\[
=\left\langle \int_{G_2}
\left((T^{s'^{-1}})^*T^{s^{-1}}\right)^{t^{-1}}s^{-1}u\, d\mu_2(t),\,
s'^{-1}u
\right\rangle_U
=\left\langle \mu_2
\left((T^{s'^{-1}})^*T^{s^{-1}}\right)s^{-1}u,\,
s'^{-1}u
\right\rangle_U.
\]
We conclude that indeed,
\[ \|\mu_1T\mu_2u\|_U^2 \leq \langle k\phi,k'\phi\rangle_{L^2(G_1\times G_1\times G_2,U)} 
\]
\[
=\iiint_{G_1\times G_1\times G_2} \langle k\phi(s,s',t),k'\phi(s,s',t)\rangle_U \,d\mu_1(s)\,d\mu_1(s') \,d\mu_2(t)
\] \[
=\iint_{G_1\times G_1}
\left\langle
\mu_2\!\left((T^{s'^{-1}})^*T^{s^{-1}}\right)s^{-1}u,\,
s'^{-1}u
\right\rangle_U
\,d\mu_1(s)\,d\mu_1(s').\]
\end{proof}

\subsection{Spaces over \texorpdfstring{$X$}{X}} \label{subse:overX}

In this subsection we will elaborate on the estimate of Lemma~\ref{lem:operator-estimate} obtained in the previous subsection in a special setting,
and after some preparation we will prove Lemma~\ref{lem:mixed}.
The Hilbert space $U$ considered earlier will have an extra structure of a module over the algebra $L^\infty(X)$ in a way compatible with the $G_1\times G_2$-action. The operator $T \in B(U)$ will be specialized to a multiplication operator $f\in L^\infty(X)$.
We will explain this setup precisely. 
The objects $X$, $m$, $G_1$, $G_2$, $\mu_1$, $\mu_2$, $V$ and $U$, will be fixed, once introduced below, for the entire subsection.

Let $G_1$ and $G_2$ be locally compact second countable groups acting by commuting measure-preserving transformations on a probability space $(X,m)$. 
We will consider the corresponding unitary representation of $G=G_1\times G_2$ on the Hilbert space $L^2(X)$.
We will interpret each $g\in G$ as an operator, denoting its action on $\phi\in L^2(X)$ by $g\phi$, where for $x\in X$, $g\phi(x)=\phi(g^{-1}x)$.
We will also consider the multiplication action of the von Neumann algebra $L^\infty(X)$ on $L^2(X)$.
We will interpret each $f\in L^\infty(X)$ as an operator on $L^2(X)$, denoting its action on $\phi$ by $f\phi$, where for $x\in X$, $f\phi(x)=f(x)\phi(x)$.
The restricted action of $G$ on $L^\infty(X)$ is by von Neumann algebra automorphisms.
We will denote the action of $g\in G$ on $f\in L^\infty(X)$ by $f^g$, where for $x\in X$, $f^g(x)=f(g^{-1}x)$.
Note that $f^g=gfg^{-1}$, where either side of the equation is considered as operator on $L^2(X)$,
hence the choice of our notation.

Let $V$ be a Hilbert space and consider $U=L^2(X,V)$. 
The algebra $L^\infty(X)$ acts on $U$ by fiberwise scalar multiplication, and we thus regard each $f \in L^\infty(X)$ as an operator on $U$.
We fix a unitary representation of $G$ on $U$ which is compatible with the $G$-action on $X$: the interpretation of $f^g\in L^\infty(X)$ as an operator on $U$ agrees with the composition of operators 
$gfg^{-1}$, so that we have the equation $f^g=gfg^{-1}$.

Fix symmetric compactly supported probability measures $\mu_1$ on $G_1$ and $\mu_2$ on $G_2$. 
When considering the Hilbert space $L^2(G_i)$ it is implicitly understood that $G_i$ is taken with respect to the probability measure $\mu_i$ (and not the Haar measure!).
Similarly, $L^2(X\times G_1\times G_1)$ is taken with respect to the probability measure $m\times \mu_1\times \mu_1$, etc.
We will consider each $\mu_i$ as an averaging operator on the various Hilbert spaces on which $G_i$ act. The role of the symbols $\mu_i$ will be always explicitly explained.
For example, when $\mu_1$ is considered as an operator on $L^2_0(X\times X)$ we will denote its operator norm by $\|\mu_1\|_{L^2_0(X\times X)\to L^2_0(X\times X)}$.
In this regard we note that when we consider the representation of $G_i$ on $L^2(X\times X)$ it is always with respect to the diagonal action of $G_i$,
and we interpret the operators of $\mu_i$ accordingly.

The measures $\mu_i$ serve also as operators on the space $L^\infty(X)$, which itself is considered as a space of multiplication operators. For $f\in L^\infty(X)$ we thus get 
\[
\mu_i(f)=\int_{G_i}f^g\,d\mu_i(g).
\]
Beware not confused the multiplication operator on $U$ by the function 
$\mu_i(f)\in L^\infty(X)$ and the operator $\mu_i f$, which is the composition of the averaging operators $\mu_i$ with the multiplication operator $f$ on $U$. 

In Lemma~\ref{lem:operator-estimate} we associated with $T\in B(U)$ and every $s,s'\in G_1$ and $t\in G_2$ the operators
$\left((T^{s'^{-1}})^*T^{s^{-1}}\right)^{t^{-1}}$ in $B(U)$ and their averages over $t\in G_2$,
$\mu_2\!\left((T^{s'^{-1}})^*T^{s^{-1}}\right)$.
Taking $f\in L^\infty(X)$ for $T$, the latter expression specializes to $\mu_2\bigl(f^{s^{-1}}\overline{f^{s'^{-1}}}\bigr)$. Varying $s$ and $s'$, we get a function depending on $(x,s,s')$
\begin{equation} \label{eq:H_f}
    H_f \in L^\infty(X\times G_1\times G_1), \quad H_f(x,s,s')=\mu_2\bigl(f^{s^{-1}}\overline{f^{s'^{-1}}}\bigr).
\end{equation}
We now prove an $L^2$-norm estimate on this $L^\infty$-function.

\begin{lemma}\label{lem:scalar-estimate}
Fix $r\geq 0$ such that both
\begin{equation} \label{eq:r}
\|\mu_2\|_{L^2_0(X)\to L^2_0(X)}\leq r \quad \mbox{and} \quad 
\|\mu_1\|_{L^2_0(X\times X)\to L^2_0(X\times X)}\leq r.    
\end{equation}
Then for every $f\in L^\infty(X)\cap L^2_0(X)$ we have
\[
\left\|H_f\right\|_
{L^2(X\times G_1\times G_1)}
\leq 2r\|f\|_{L^\infty(X)}^2.
\]
\end{lemma}

Recall that the measure taken here on $X\times G_1\times G_1$ is the probability measure $m\times\mu_1\times\mu_1$.

\begin{proof}
Fix $f\in L^\infty(X)\cap L^2_0(X)$. We consider 
the function 
\[ 
    \bar{H}_f \in L^\infty(X\times G_1\times G_1), \quad \bar{H}_f(x,s,s')=m\bigl(f^{s^{-1}}\overline{f^{s'^{-1}}}\bigr)
\]
and note that it is independent of $x$.
Clearly,
\begin{equation} \label{eq:H_f}
   \|H_f\|_{L^2(X\times G_1\times G_1)} 
\leq 
\|H_f-\bar{H}_f\|_{L^2(X\times G_1\times G_1)}
+\|\bar{H}_f\|_{L^2(X\times G_1\times G_1)}. 
\end{equation}
We will show that each summands on the right hand side is bounded by $r\|f\|_{L^\infty(X)}^2$.

\medskip
\noindent {\bf Claim:}
$\|H_f-\bar{H}_f\|_{L^2(X\times G_1\times G_1)} \leq r\|f\|_{L^\infty(X)}^2$.    

Fix $s,s'$.
Consider the function $f^{s^{-1}}\overline{f^{s'^{-1}}}$ in $L^\infty(X)$ as an $L^2$ function. Its projection on the constant function is 
$m(f^{s^{-1}}\overline{f^{s'^{-1}}})$ and its projection on $L^2_0(X)$ is their difference, which satisfies
\[
\left\|f^{s^{-1}}\overline{f^{s'^{-1}}}
-m(f^{s^{-1}}\overline{f^{s'^{-1}}})\right\|_{L^2_0(X)}
\leq
\left\|f^{s^{-1}}\overline{f^{s'^{-1}}}
\right\|_{L^2(X)}
\leq \|f^{s^{-1}}\overline{f^{s'^{-1}}}\|_{L^\infty(X)}
\leq \|f\|_{L^\infty(X)}^2.
\]
Since $\mu_2m=m$ and by \eqref{eq:r} we get 
\[
\left\|H_f(s,s')-\bar{H}_f(s,s') \right\|_{L^2_0(X)}=
\left\|\mu_2\left(f^{s^{-1}}\overline{f^{s'^{-1}}}
-m(f^{s^{-1}}\overline{f^{s'^{-1}}})\right)\right\|_{L^2_0(X)}
\leq r\|f\|_{L^\infty(X)}^2.
\]
Integrating over $G_1\times G_1$ proves the claim.

\medskip
\noindent {\bf Claim:}
$\|\bar{H}_f\|_{L^2(X\times G_1\times G_1)} \leq r\|f\|_{L^\infty(X)}^2$. 

Fix $s,s'$.
Observe that
\[
m(f^{s^{-1}}\overline{f^{s'^{-1}}})
=\langle s^{-1}f,s'^{-1}f\rangle_{L^2(X)}.
\]
We set
\[ f\otimes \bar{f}\in L^2(X\times X), \quad f\otimes \bar{f}(x,x')=f(x)\bar{f}(x'), \]
and get
\[
\left|m(f^{s^{-1}}\overline{f^{s'^{-1}}})\right|^2
=\langle s^{-1}f,s'^{-1}f\rangle_{L^2(X)}
\langle s^{-1}\bar{f},s'^{-1}\bar{f}\rangle_{L^2(X)}
=
\left\langle s^{-1}(f\otimes\overline f),\,
s'^{-1}(f\otimes\overline f)\right\rangle_{L^2(X\times X)}.    
\]
By integrating over $G_1\times G_1$ we get that 
\[
\|\bar{H}_f\|^2_{L^2(X\times G_1 \times G_1)}= \iint_{G_1\times G_1}\left\|m(f^{s^{-1}}\overline{f^{s'^{-1}}})\right\|^2
\]
\[
=
\iint_{G_1\times G_1}
\left\langle s^{-1}(f\otimes\overline f),\,
s'^{-1}(f\otimes\overline f)\right\rangle_{L^2(X\times X)} \,d\mu_1\times d\mu_1(s,s')
\]
\[
=
\left\langle \int_{G_1} s^{-1}(f\otimes\overline f)\,d\mu_1(s),\,
\int_{G_1}s'^{-1}(f\otimes\overline f)\,d\mu_1(s')\right\rangle_{L^2(X\times X)}
=
\left\|\mu_1(f\otimes\overline f)\right\|_{L^2(X\times X)}^2
\]
We remark by passing that the above expression could be interpreted as in the setup of Diagram~\eqref{diagWG} and Equation~\eqref{eq:pairingj}, specialized to $G_1$ and $w=f\otimes\overline f$ in $W=L^2(X\times X)$.
Since $f$ is in $L^2_0(X)$, $f\otimes\overline f$ is in $L^2_0(X\times X)$
and we conclude by Equations \eqref{eq:r} that
\[
\|\bar{H}_f\|_{L^2(X\times G_1 \times G_1)}=
\|\mu_1(f\otimes\overline f)\|_{L^2(X\times X)}
\leq r\|f\otimes\overline f\|_{L^\infty(X\times X)}=r\|f\|_{L^\infty(X)}^2, 
\]
which proves the claim.

The lemma now follows from \eqref{eq:H_f} and the two above claims.
\end{proof}

We have a natural map $U\to L^2(X)$, $u\mapsto |u|$, where for $x\in X$, $|u|(x)=\|u(x)\|_V$. 
This map, while non-linear, is obviously norm preserving and $L^\infty(X)_+$-equivariant. It is also $G$-equivariant, as for $g\in G$ and $u\in U$, for every $f\in L^\infty(X)_+$, 
\[
\int_X f|gu|^2\,dm
=\langle g^{-1}fgu,u\rangle_U
=\int_X f^{g^{-1}}|u|^2\,dm
=\int_X f(g|u|)^2\,dm.
\]
It follows that $|gu|=g|u|$. 
Note that averaging over $G_i$ and using the triangle inequality in $V$ gives
\[
|\mu_i u|\leq \mu_i(|u|),
\]
where on the LHS $\mu_i$ is considered as an operator on $U$ and on the RHS it is considered as an operator on $L^2(X)$.

\begin{lemma}\label{lem:mixed}
Under the hypotheses of Lemma~\ref{lem:scalar-estimate}, for every $f\in L^\infty(X)\cap L^2_0(X)$,
\[
\|\mu_1f\mu_2\|_{U\to U}
\leq\bigl(\sqrt{2r}+r\bigr)^{1/2}\|f\|_{L^\infty(X)}.
\]
\end{lemma}

\begin{proof}
without loss of generality assume $\|f\|_{L^\infty(X)}\leq1$. 

\medskip
\noindent {\bf Claim:}
Assuming $u\in U$ satisfies $|u|\leq1$, we have  $\|\mu_1f\mu_2u\|_U\leq\sqrt{2r}$.

Applying Lemma~\ref{lem:operator-estimate} to $T=f$ we get
\[
\|\mu_1f\mu_2u\|_U^2
\leq
\iint_{G_1\times G_1}
\bigl\langle
\mu_2\bigl(f^{s^{-1}}\overline{f^{s'^{-1}}}\bigr)s^{-1}u,\,
s'^{-1}u
\bigr\rangle_U
\,d\mu_1(s)\,d\mu_1(s').
\]
For almost every $x\in X$, Cauchy--Schwarz in $V$ gives
\[
\begin{aligned}
&\left|\left\langle
\mu_2\bigl(f^{s^{-1}}\overline{f^{s'^{-1}}}\bigr)(x)(s^{-1}u)(x),\,
(s'^{-1}u)(x)
\right\rangle_V\right|\\
&\qquad\leq
\left|\mu_2\bigl(f^{s^{-1}}\overline{f^{s'^{-1}}}\bigr)(x)\right|
\,\|(s^{-1}u)(x)\|_V\,\|(s'^{-1}u)(x)\|_V\\
&\qquad\leq
\left|\mu_2\bigl(f^{s^{-1}}\overline{f^{s'^{-1}}}\bigr)(x)\right|\\
&\qquad=|H_f(x,s,s')|.
\end{aligned}
\]
Integrating over $x,s,s'$ pairs the function on the last line with the constant function $1$ in $L^2(X\times G_1\times G_1)$. Since $1$ has norm one, Cauchy--Schwarz followed by Lemma~\ref{lem:scalar-estimate} gives
\[
\|\mu_1f\mu_2u\|_U^2
\leq
\left\|H_f\right\|_{L^2(X\times G_1\times G_1)}
\leq2r,
\]
and the claim follows. 

Let now $u$ be arbitrary in the unit ball of $U$, and let $w\in U$ be the vector which normalizes $\mu_2u$ pointwise at all points $x$ where $|\mu_2u|(x)>1$ and leaves it unchanged at all other points. Equivariance of the pointwise norm gives $|\mu_2u|\leq\mu_2(|u|)$, and $\int_X|u|\,dm\leq1$. Hence
\[
\begin{aligned}
\|\mu_2u-w\|_U
&=\bigl\|(|\mu_2u|-1)_+\bigr\|_{L^2(X)}\\
&\leq
\left\|\mu_2\left(|u|-\int_X|u|\,dm\right)\right\|_{L^2(X)}
\leq r.
\end{aligned}
\]
Since $|w|\leq1$, the claim gives
\[
\|\mu_1f\mu_2^2u\|_U
\leq 
\|\mu_1f\mu_2(\mu_2 u-w)\|_U+\|\mu_1f\mu_2w\|_U
\leq r+\sqrt{2r}.
\]
Taking the supremum over the unit ball and using self-adjointness of the averaging operators, we obtain
\[
\|\mu_1f\mu_2\|_{U\to U}^2
=\|\mu_1f\mu_2^2\overline f\,\mu_1\|_{U\to U}
\leq\|\mu_1f\mu_2^2\|_{U\to U}
\leq\sqrt{2r}+r.
\]
Rescaling $f$ proves the lemma.
\end{proof}

\subsection{A qualitative conclusion} \label{subsec:qulitative}
We are now ready to apply the preceding estimates
in order to get a qualitative conclusion, that a certain product of operators is 0.
We will do it by applying Lemma~\ref{lem:mixed} 
to convolution powers of the measures $\mu_1$ and $\mu_2$.

\begin{lemma}\label{lem:vanishing}
Assume both $\|\mu_2\|_{L^2_0(X)\to L^2_0(X)}< 1$ 
and $\|\mu_1\|_{L^2_0(X\times X)\to L^2_0(X\times X)}<1$.    
Then there exists $0<\alpha<1$ such that the spectral projections
\[
E_1=E_{\mu_1,\alpha}=\mathbf 1_{[\alpha,1]}(\mu_1),
\qquad
E_2=E_{\mu_2,\alpha}=\mathbf 1_{[\alpha,1]}(\mu_2)
\]
on $U$ satisfy
\[
E_1 f E_2=0
\qquad\bigl(f\in L^\infty(X)\cap L^2_0(X)\bigr).
\]
\end{lemma}

\begin{proof}
Fix $r<1$ such that Equation~\eqref{eq:r} which is used in Lemmas~\ref{lem:scalar-estimate} and Lemma~\ref{lem:mixed} is satisfied
and choose $r^{\frac{1}{8}}<\alpha<1$. 
For each positive integer $n$, the convolution powers $\mu_1^{*n}$ and $\mu_2^{*n}$ satisfy Equation~\eqref{eq:r} with $r^n$ in place of $r$. Applying Lemma~\ref{lem:mixed} to their averaging operators on $U$ gives
\[
\|\mu_1^n f\mu_2^n\|_{U\to U}
\leq \bigl(\sqrt{2r^n}+r^n\bigr)^{1/2}\|f\|_{L^\infty(X)}
\leq (1+\sqrt2)^{1/2}r^{n/4}\|f\|_{L^\infty(X)}.
\]
On $E_iU$, the restriction of $\mu_i^n$ has an inverse of norm at most $\alpha^{-n}$. Since $E_i$ commutes with $\mu_i$, compressing the estimate to an operator from $E_2U$ to $E_1U$ and applying the two inverses yields
\[
\|E_1fE_2\|_{U\to U}
\leq (1+\sqrt2)^{1/2}
\left(\frac{r^{1/4}}{\alpha^2}\right)^n
\|f\|_{L^\infty(X)}.
\]
Letting $n$ tend to infinity gives $E_1fE_2=0$.
\end{proof}

\section{The strong spectral gap conjecture} \label{sec:SSG}
In this section, we prove Theorem \ref{thm:main_lcsc}, which is a version of Theorem \ref{thm:main} in a rather abstract setting. Its proof combines Lemma \ref{lem:vanishing} with the content of \S\ref{sec:generalities}. Let $G=G_1\times\cdots\times G_r$, where $r\geq2$ and $G_i$ are locally compact second countable groups. Let $\Gamma<G$ be a lattice. Let $V$ be a separable unitary representation of $\Gamma$, and put $U=\Ind_\Gamma^G V$. Equip $X=G/\Gamma$ with its invariant probability measure $m$. 
The following will be assumed throughout the section.

\begin{assumption} \label{SGass}
    The action of each factor $G_i$ on the tensor product $L^2_0(X) \otimes L^2_0(X)$ has a spectral gap.
\end{assumption}

This assumption implies also that the representation of each factor $G_i$ on $L^2_0(X)$ has a spectral gap.
Indeed, if $f_i$ is an almost invariant sequence in $L^2_0(X)$
then $f_i\otimes 1$ is an almost invariant sequence in $L^2_0(X\times X)$.
Note that as $G$-representation,
\[ L^2_0(X\times X) \cong (L^2_0(X) \otimes L^2_0(X)) \oplus (L^2_0(X) \otimes \mathbb{C}) \oplus  (\mathbb{C} \otimes L^2_0(X))\]
It follows that Assumption~\ref{SGass} is equivalent to the assumption that 
each factor $G_i$ has a spectral gap on $L^2_0(X\times X)$.
Note also that the fact that each factor $G_i$ has a spectral gap on $L^2_0(X)$ implies that $\Gamma<G$ is irreducible.

We fix admissible measures $\mu_i \in \mathrm{Prob}(G_i)$ that detect spectral gaps in $G_i$-representations, as in \S\ref{sec:generalities}.
Using Lemma \ref{lem:vanishing}, we fix $\alpha$ 
such that 
the spectral projections $E_i=\mathbf 1_{[\alpha,1]}(\mu_1)$
on $U$ satisfy
$E_i f E_j=0$
For every $i\neq j$ and
$f\in L^\infty(X)\cap L^2_0(X)$.
Let $g,h \in G$. Since $G_i, G_j$ commute,  $E_j^g$ and $E_i^h$ are conjugates of $E_j,E_i$ by the same element and so $E_i^h fE_j^g=0$ for every $f \in L^\infty(X) \cap L^2_0(X)$.
\begin{lemma}\label{lem:flatintersection}
If $i\ne j$, the closed $G$-invariant subspace generated by $\im(E_iE_j)$ is constant-norm.
\end{lemma}
\begin{proof}
The projections $E_i,E_j$ commute. If $u,w$ belong to their common image, then $gu\in\im E_j^g$ and $hw\in\im E_i^h$. But Since $E_i^hfE_j^g=0$ we have $\langle fgu,hw\rangle=0$ for every $f\in L^\infty(X)\cap\Hil$. The identity passes to the closed span, so Lemma~\ref{lem:criterion} applies.
\end{proof}
\begin{lemma}\label{lem:orthogonal}
Assume that $V$ is disjoint from $G$-representations. Let $U_i$ be the closed $G$ and $L^\infty(X)$-invariant span of $\im E_i$. The spaces $U_i$ are mutually orthogonal.
\end{lemma}
\begin{proof}
Let $i \ne j$. By Lemma~\ref{lem:flatintersection}, the closed $G$-invariant span of $\im(E_iE_j)$ is constant-norm. Our assumption that $V$ is disjoint from $G$-representations forces $E_iE_j=0$ by Lemma \ref{lem:eval}. Combining this with the known vanishing whenever $f \in L^\infty(X)\cap L^2_0(X)$ gives that $E_ifE_j=0$ for all $f \in L^\infty(X)$.

Take generators $fgu\in U_j$ and $khw\in U_i$, where $u\in\im E_j$ and $w\in\im E_i$, $f,k \in L^\infty(X)$ and $g,h \in G$. We have:
\[
\langle fgu,khw\rangle
=\bigl\langle E_i^h(\overline{k}f)E_j^g\,gu,hw\bigr\rangle=0.
\]
Taking closed spans gives $U_i\perp U_j$.
\end{proof}

\begin{theorem}\label{thm:main_lcsc}
Assume Assumption \ref{SGass} and Let $V$ be a separable unitary $\Gamma$-representation which is disjoint from $G$-representations. Then $V$ has a spectral gap. Moreover, $V$ admits an orthogonal decomposition into $\Gamma$-subrepresentations
\[
V=V_0\oplus V_1\oplus\cdots\oplus V_r
\]
such that $G_i$ has a spectral gap on $\Ind_\Gamma^G V_j$ whenever $i \ne j$.
\end{theorem}
\begin{proof}
For each $i$, apply Construction~\ref{cons:gap} with $H=G_i$, the measure $\mu_i$, and the common cutoff $\alpha$ given by Lemma~\ref{lem:vanishing}. This gives $V_i\subseteq V$ and $U_i=\Ind_\Gamma^G V_i$, with $\mu_i$ of operator norm at most $\alpha$ on $U_i^\perp$.

Lemma \ref{lem:orthogonal} applies, since $V$ is assumed to be disjoint from $G$-representations, and hence the $U_i$ are mutually orthogonal. By Lemma~\ref{lem:basic}, the $V_i$ are mutually orthogonal. Set
\[
V_0=(V_1\oplus\cdots\oplus V_r)^\perp,\qquad
U_0=\Ind_\Gamma^G V_0.
\]
Then $U=U_0\oplus U_1\oplus\cdots\oplus U_r$. For each $i$, the norm bound on $U_i^\perp$ gives spectral gap for $G_i$ on every $U_j$ with $j\ne i$. The measures $\mu_i$ and the bound $\alpha$ are independent of $V$. Since $r\geq2$, every induced summand has spectral gap for at least one factor, in particular for $G$. Hence the whole space $U$ has spectral gap for $G$. By Lemma~\ref{lem:transfer}, $V$ has spectral gap.
\end{proof}

\section{Semisimple groups} \label{subsec:ss}
In this section, we move from the abstract setting to that of semisimple groups and arithmetic lattices, and prove the consequences from the introduction. 
We fix a semisimple group $G=\prod_{i=1}^r G_i$ as in \S\ref{subsec:convention} and an irreducible lattice $\Gamma \leq G$. We begin by showing Theorem \ref{thm:main_lcsc} applies to $G$.
\begin{proof}[Proof of Theorem \ref{thm:main} and Theorem \ref{thm:weakmain}]
    In view of Theorem \ref{thm:main_lcsc}, we only need to verify Assumption~\ref{SGass}. By Margulis' arithmeticity theorem we know that $\Gamma$ is arithmetic, that is, $\Gamma$ is commensurable to a congruence lattice $\Lambda$. Clozel's Theorem \cite[Theorem~3.1]{Clozel} implies that the factors $G_i$ have a spectral gap on $L^2_0(G / \Lambda)$. By Klienbok-Margulis \cite[subsection~3.1]{KleinbokMargulis} the factors have a spectral gap on $L^2_0(G / \Gamma)$ as well. The spectral gap passes to the tensor product $L^2_0(G / \Gamma) \otimes L^2_0(G / \Gamma)$ by Gorfine \cite[Theorem~1.1]{Gorfine}. 
\end{proof}
 
\subsection{Consequences of the spectral gap theorem}
In this subsection we will prove all of the consequences of Theorem \ref{thm:weakmain} and Theorem \ref{thm:main} stated in the introduction, and a few more. For the rest of the section we fix an irreducible lattice $\Gamma$ in a higher rank semisimple group $G = \prod_{i=1}^r G_i$ with no compact factors and prove the corresponding conjectures for $\Gamma$.

In most of the proofs we will use Theorem \ref{thm:weakmain}, which allows us to extend a representation from $\Gamma$ to $G$. We will then use the the Howe-Moore property for $G$ to get a contradiction. Recall that Howe-Moore states that any $G$-representation with no invariant vectors for any factor is mixing. 

If a $\Gamma$-representation extends to $G$ with one factor acting trivially, the representation actually extends to the product of the other factors from the projection of $\Gamma$. Thus, when working with a $\Gamma$-representation which extends to $G$, we will always assume that there is a (pehaps empty) set of factors that act trivially, and the rest act with no invariants. If this set is empty, the representation extends to $G$ via the discrete embedding; if this set is non-empty, we will use the extension via the dense embedding. We will not always bother to explicitly decompose representations extending to $G$ according to these two cases, since after passing to a sub representation we can simply assume one of them holds.

\begin{proof}[Proof of Theorem \ref{thm:char rig}]
    For this proof, we build on \cite{BBHP}, and refer the reader there for a more thorough exposition to the notions used. By \cite[Theorem~A]{BBHP}, $\Gamma$ is charmenable. In particular, every character $\varphi$ that is not supported on the amenable radical of $\Gamma$ (which is just the center) is both:
    \begin{enumerate}
        \item \textit{von Neumann amenable}:  the von Neumann algebra of its GNS representation $\pi_\varphi$ is amenable.
        \item \textit{Bekka amenable}: $\pi_\varphi \otimes \overline{\pi_\varphi}$ weakly contains the trivial representation.
    \end{enumerate}
    Let $\varphi$ be such a character, and assume towards contradiction that it is not finite dimensional.  $\sigma =\pi_\varphi \otimes \overline{\pi_\varphi}$ does not have a spectral gap, and it is a tracial, von Neumann amenable representation. By Theorem \ref{thm:weakmain}, there exists a subrepresentation $V \leq \sigma$ which extends to $G$. $V$ is again a tracial, von Neumann amenable representation. Since $\varphi$ is not finite dimensional, $V$ does not have $\Gamma$ invariant vectors. Upon replacing $V$ with a further non $0$ subrepresentation we may assume that a (perhaps empty) set of factors of $G$ acts trivially, and the other factors act with no invariants. We denote the trace of $V$ by $\psi$. 
    
    If no factor of $G$ has invariant vectors, $V$ is a mixing $G$ representation by Howe-Moore, and thus $\psi$ is $\Gamma$-mixing. A mixing trace must vanish on any infinite conjugacy class, so $\psi$ is supported on the center of $\Gamma$. But $\psi$ is a von Neumann amenable trace, which implies that $\Gamma$ is amenable. This yields a contradiction. 
    
    If $G$ has a nontrivial set of factors acting trivially, write $G=H_1 \times H_2$, where $H_1$ is the product of all factors acting trivially. Then $V$ extends to $H_2$ from the dense projection of $\Gamma$. $\psi$ is a matrix coefficient of $V$ and thus extends from $\Gamma$ to a continuous function on $H_2$. By density of $\Gamma$, $\psi$ is $H_2$-conjugation invariant. By Howe-Moore, $\psi \in C_0(H_2)$, which is a contradiction.

    Charfiniteness of $\Gamma$ follows from character rigidity, charmenability, and from the fact $\Gamma$ has finitely many isomorphism classes of unitary representations at each  finite dimension. The latter follows from Margulis superrigidity, as explained in \cite[Proposition~7.1]{BBHP}. 
\end{proof}
\begin{proof}[Proof of Theorem \ref{thm:sz}]
    By \cite[Proposition~7.1]{BBHP}, $\Gamma$ has finitely many isomorphism classes of unitary representations at each  finite dimension. The theorem now follows from \cite[Theorem~8.1]{DGGHL}.
\end{proof}
\begin{proof}[Proof of Theorem \ref{thm:coamenable}]
    Let $A$ be a coamenable subgroup of $\Gamma$, and assume towards contradiction that it is of infinite index. The image of $A$ has unbounded projection to any factor $G_i$. Indeed, recall that a subgroup $\Delta_1$ is coamenable in $\Delta_2$ if and only if the following fixed point property holds \cite[Page~44]{Eymard}: for every affine action of $\Delta_2$ on a compact convex set that has a $\Delta_1$-fixed point, there is a $\Delta_2$ fixed point. From this characterization it is clear that coamenability of $A$ in $\Gamma$ implies coamenability of $\overline{A}$ in $\overline{\Gamma}$, where the bar denotes closure in $G_i$ after the projection. But $\Gamma$ is dense in $G_i$, and $G_i$ is not amenable, so $A$ can not have precompact image.

    By Theorem \ref{thm:weakmain}, $L^2(\Gamma / A)$ is not disjoint from $G$-representations, so it has a subrepresentation $V$ which extends to $G$. By passing to a further non $0$ subrepresentation we can assume that some of the factors of $G$ act trivially and the rest do not have invariant vectors. By Howe-Moore $V$ is mixing as a representation of the remaining factors, contradicting the fact that the projection of $A$ is unbounded and fixes a nonzero vector.
\end{proof}
\begin{proof}[proof of Theorem \ref{thm:tau}]
    Assume towards contradiction that $\Gamma$ does not have property (T;FD). Let $V$ be a representation which is a direct sum of finite dimensional representations, and does not have a spectral gap. We may assume that $V$ has no invariants. After replacing $V$ by a subrepresentation, we may assume $V$ extends to $G$ by Theorem \ref{thm:weakmain}. Every vector in a finite dimensional summand is not mixing for $\Gamma$, so it is not mixing for $G$. By Howe-Moore, we may assume that some factors of $G$ act trivially, and the others act with no invariants. But this means that $V$ extends to some factor of $G$, contradicting the fact that semisimple groups have no non trivial finite dimensional unitary representations.
\end{proof}
\begin{proof}[Proof of Theorem \ref{thm:cohomological rigidity}]
    Fix $G$ and $\Gamma$ as in the theorem, and let $V$ be a unitary representation of $\Gamma$ which is disjoint from $G$-representations. Denote $r=\mathrm{rank}(G)$, and fix $j < r$. We will prove that $H^j(\Gamma;V)=0$. First, it is enough to prove that $H^j(G;U)=0$, where $U=\mathrm{Ind}_\Gamma^G(V)$. If $\Gamma$ is a uniform lattice this follows from Shapiro's lemma. In case $\Gamma$ is non-uniform, we use the methods of polynomial cohomology developed in \cite[Section~6]{BaderSauer}. By \cite[Theorem~6.23]{BaderSauer}, the map $H^j(G;U) \to H^j(\Gamma;V)$ is surjective below the polynomial rank of $\Gamma$, $\mathrm{rank}_\mathrm{pol}(\Gamma)$. For semisimple Lie groups, $\mathrm{rank}_\mathrm{pol}(\Gamma) \geq r$ by Leuzinger-Young \cite[Theorem~1.2]{MR4250389}.

   Let $V=V_0 \oplus V_1 \oplus \dots \oplus V_r$ be the decomposition from Theorem \ref{thm:main}, and assume without loss of generality that we work with one of these summands. This implies that for $U$, each simple factor of $G$ except maybe one has a spectral gap. If each factor has a spectral gap, $H^j(G;U)=0$ by \cite[Theorem~5.8]{BaderSauer}. Otherwise, We may write $G=H_1 \times H_2$, where $H_1$ is of rank $1$, and $H_2$ (which is of rank $r-1$) satisfies that each of its factors has a spectral gap on $U$. We aim to use \cite[Corollary~2.24]{B3S}. To that end, we replace $H_2$ by a uniform lattice in it, and denote it by $\Lambda$. It is enough to prove the vanishing of cohomology for $H^j(H_1 \times \Lambda;U)$. We are now precisely in the setting of \cite[Corollary~2.24]{B3S}, and the result follows if we establish the following facts:
   \begin{enumerate}
       \item $H^k(\Lambda;U)=0$ for $0 \leq k \leq r-2$. This follows from \cite[Theorem~5.8]{BaderSauer}, after replacing $\Lambda$ again with $H_2$, using Shapiro's lemma and noting that the spectral gap for each factor of $H_2$ is preserved by the induction \cite[Theorem~1.1]{Gorfine}
       \item $H^{r-1}(\Lambda;U)$ is Hausdorff. We use \cite[Theorem~16]{BGGS}: it tells us that non-Hausdorffness of $H^{r-1}(\Lambda;U)$ implies the existance of an irreducible $r-2$-cohomological representation in the support of $U$, but this is ruled out by the same arguments as the original $U$.
       \item $H_1$ satisfies $U^{H_1}=\{0\}$. Indeed, $H_1$ does not necessarily have a spectral gap on $U$, but it does not have invariant vectors. An $H_1$-invariant vector in $U$ will correspond to a $G$-extendable subrepresentation for $\Gamma$ in $V$, and such does not exist by our assumptions.
   \end{enumerate}
We have thus established the vanishing of cohomology below the rank for representations that are disjoint from $G$-representations. The rest of the theorem follows easily, in the same way \cite[Theorem~D]{BaderSauer} is proved.
\end{proof}

\subsection{The too strong Conjecture}
It is natural to ask whether Theorem \ref{thm:main} can be strengthened. Let $V$ be a $\Gamma$-representation which is disjoint from $G$-representations. Is it true that $\mathrm{Ind}_\Gamma^G V$ has a spectral gap for each factor $G_i$? This stronger statement was conjectured in \cite[Conjecture~106]{BaderSauerSurvey} and turns out to be false. We now give a counterexample.
\begin{example}\label{example:counterexample}
    Let $G_1=\mathrm{SL}_2(\mathbb R)$, $G_2=\mathrm{SL}_2(\mathbb Q_p)$, and $G=G_1\times G_2$. Let $\Gamma<G$ be a torsion-free irreducible lattice. Set $K_2=\mathrm{SL}_2(\mathbb Z_p)$ and $\Delta=\Gamma\cap(G_1\times K_2)$.
    Then $\Delta$ is a lattice in $G_1\times K_2$, and projection to $G_1$ identifies $\Delta$ with a lattice in $G_1$. Fix a normal subgroup $N\lhd\Delta$ such that $\Delta/N\simeq\mathbb Z$. Consider the quasi-regular representation $V=\ell^2(\Gamma/N)$ of $\Gamma$, and let $U=\Ind_\Gamma^G V\simeq L^2(G/N)$.  $V$ is a counterexample to the too strong conjecture.

    We first claim that $U$ does not have spectral gap for $G_1$. The regular representation of $\Delta/N\simeq\mathbb Z$ has no spectral gap. By Lemma \ref{lem:transfer} the induction from $\Delta$ to $G_1\times K_2$, which is $L^2((G_1\times K_2)/N)$, also has no spectral gap. The claim is proved by identifying this space as a $G_1$-invariant subspace of $U$.

    Next, we claim that $V$ is disjoint from $G$-representations. Let $W$ be a $G$-representation and $T\colon V\to W|_\Gamma$ a $\Gamma$ equivariant map. We will show $T=0$. Denote the projection on to $W^{G_1}$ by $P$. Since $G_1$ is normal in $G$, P commutes with $G$. The vector $\delta_N$ is cyclic in $V$ and fixed by $N < G_1 \times K_2$, we denote $w = T\delta_N$. Let $n_i = (k_i,s_i)$ be a sequence in $N$ with $s_i$ unbounded. Since $n_iw = w$, we have $s_iw = k_i^{-1}w \in K_2w$. Therefore the sequence $s_i(I-P)w$ is precompact. Since $s_i$ is unbounded in $G_1$ and $\im(I-P)$ has no $G_1$-invariants, it follows from Howe--Moore that $(I-P)w =0$ so $w$ is $G_1$-fixed. As a result $\Delta w \subseteq K_2 w$. The regular representation of $\Delta/N$ on $\ell^2(\Delta/N)$ is mixing, so the translates of $w$ converge weakly to zero as the translating cosets escape to infinity in $\Delta/N$. On the other hand $\Delta w$ is precompact, so we must have that $w = T\delta_N = 0$. Since $\delta_N$ is cyclic, $T = 0$.
\end{example}
\begin{remark}
    Example \ref{example:counterexample} might seem special to the $p$-adic setting. In fact, one can find counterexamples also in the setting of Lie groups. We will not give them here.
\end{remark}

\bibliographystyle{amsplain}
\bibliography{bibliography}

\end{document}